\documentclass[11pt,letterpaper]{article}
\usepackage[T1]{fontenc}
\usepackage[utf8]{inputenc}
\usepackage{lmodern}
\usepackage[margin=1in]{geometry}
\usepackage{amsmath,amssymb,amsthm}
\usepackage{enumitem}
\usepackage[hidelinks]{hyperref}

\theoremstyle{plain}
\newtheorem{theorem}{Theorem}[section]
\newtheorem{lemma}[theorem]{Lemma}

\newtheorem{claim}[theorem]{Claim}

\theoremstyle{definition}
\newtheorem{strategy}{Strategy}

\newenvironment{claimproof}{\begin{proof}[Proof of claim]}{\end{proof}}

\newcommand{\cB}{\mathcal{B}}
\newcommand{\Pone}{P_1}
\newcommand{\Ptwo}{P_2}
\newcommand{\Qp}{Q^{+}}

\title{Drawing strong Ramsey games on an infinite complete graph}

\author{Jiangdong Ai\thanks{Corresponding author. School of Mathematical Sciences and LPMC, Nankai University, Tianjin, P.R. China. Email: \texttt{jd@nankai.edu.cn}. Partially supported by the National Natural Science Foundation of China (No.~12522117) and the Fundamental and Interdisciplinary Disciplines Breakthrough Plan of the Ministry of Education of China (JYB2025XDXM207).}
\and Xin Yan\thanks{School of Statistics and Data Science and LPMC, Nankai University, Tianjin, P.R. China.\newline Email: \texttt{xinyan123@mail.nankai.edu.cn}.}}

\date{\today}

\begin{document}
\maketitle

\begin{abstract}
In the strong Ramsey game, two players alternately claim unclaimed edges of a board, and the first to complete a copy of a prescribed graph $H$ wins. A well-known open question asks whether there exists a finite graph $H$ for which the strong Ramsey game on the countably infinite complete graph $K_\infty$ is a draw.

For each integer $t\ge 3$, let $K_{2,t+1}(t-2)$ be the graph obtained from $K_{2,t+1}$ by attaching $t-2$ pendant edges to one vertex in the part of size two. In our previous work with Gao and Xu [Strong Ramsey game on two boards, \emph{Adv. in Appl. Math.}, to appear], we proved that the game with target $K_{2,t+1}(t-2)$ is a draw on the disjoint union of two copies of $K_\infty$, and suggested that the same family might also give a draw on a single board. In this paper, we confirm this for every $t\ge 4$, thereby answering the above question in the affirmative. Moreover, we show that on the finite board $K_n$, the first player needs at least $n-3$ moves to force a win whenever $t\ge 4$ and $n\ge 6t$.


\end{abstract}

\section{Introduction}

The work of Hales and Jewett~\cite{HJ} and of Erd\H{o}s and Selfridge~\cite{ES} laid the foundations of positional game theory. Beginning in the early 1980s, Beck~\cite{Beck81} developed the theory further. Variants include Maker--Breaker games, Avoider--Enforcer games and online Ramsey games~\cite{GHK}. We refer to~\cite{Beck02,Beck08,Kri} for an overview. Here we study strong positional games, in which both players compete for the same winning sets.

The \emph{strong Ramsey game} $R(\cB,H)$ is played on a finite or infinite graph $\cB$, called the \emph{board}, with a finite \emph{target graph} $H$ which has at least one edge. Two players, $\Pone$ and $\Ptwo$, take turns claiming unclaimed edges of $\cB$, with $\Pone$ making the initial move. The first player to claim all the edges of a copy of $H$ wins, and if neither player ever achieves this, the play is a draw. We say that the game $R(\cB,H)$ \emph{is a draw} if neither player has a winning strategy. A general strategy-stealing argument establishes that $\Ptwo$ cannot have a winning strategy on any board. Suppose now that the board is the complete graph $K_n$ on $n$ vertices. By Ramsey's theorem, if $n$ is sufficiently large, then every $2$-coloring of the edges of $K_n$ contains a monochromatic copy of $H$, so no play of $R(K_n,H)$ is a draw. As this game is finite, it follows that $\Pone$ has a winning strategy in $R(K_n,H)$ for all sufficiently large $n$. This argument is non-explicit and says nothing about the number of moves that $\Pone$ needs. We write $L(\cB,H)$ for the least integer $m$ such that $\Pone$ can force a win by his $m$-th move, and we put $L(\cB,H)=\infty$ if no such $m$ exists. A \emph{round} is a move of $\Pone$ followed by a move of $\Ptwo$.

Let $K_\infty$ denote the countably infinite complete graph. Beck asked~\cite[Open Problem~1]{Beck02} whether, for each $q\ge 3$, $\Pone$ can force a win in $R(K_\infty,K_q)$ within a bounded number of moves, and he later included this question among his ``7 most humiliating open problems''~\cite[Open Problem~4.6(c), pp.~655--657]{Beck08}. Bowler and Gut~\cite[Theorem~4.3]{BG} gave a computer-assisted strategy for $K_4$ using at most $21$ moves, and the problem remains open for every $q\ge 5$. By a compactness argument~\cite{DHT}, which works for every target graph $H$, $\Pone$ has a winning strategy in $R(K_\infty,H)$ if and only if $L(K_\infty,H)<\infty$, and if and only if there is a constant $C_H$ such that $L(K_n,H)\le C_H$ for all sufficiently large $n$.

On an infinite board, $\Ptwo$ might keep making threats and thereby force $\Pone$ to defend forever. Hefetz, Kusch, Narins, Pokrovskiy, Requil\'e and Sarid~\cite{HKNPRS} showed that this indeed happens for a certain $5$-uniform hypergraph, and they asked whether $R(K_\infty,H)$ can be a draw for a finite graph $H$~\cite[Question~5.1]{HKNPRS}. David, Hartarsky and Tiba~\cite{DHT} obtained a draw for the target $K_6\setminus K_4$ on the board $K_\infty\sqcup K_\infty$, which consists of two vertex-disjoint copies of $K_\infty$, and they asked whether this target also gives a draw on $K_\infty$. Together with Gao and Xu, we found in~\cite{AGXY} an infinite family of targets with a draw on $K_\infty\sqcup K_\infty$. For integers $t\ge 2$ and $s\ge 0$, let $K_{2,t}(s)$ be the complete bipartite graph $K_{2,t}$ together with $s$ pendant edges incident with one vertex in the part of size two. It is proved in~\cite{AGXY} that, for every $t\ge 3$, $\Pone$ cannot win $R(K_n\sqcup K_n,K_{2,t+1}(t-2))$ in a number of moves bounded independently of $n$; by the same compactness argument, this means that $R(K_\infty\sqcup K_\infty,K_{2,t+1}(t-2))$ is a draw. In the concluding remarks of that paper~\cite[Section~4]{AGXY}, it was suggested that the same family might have this property on a single board. Bowler and Ortm\"uller~\cite{BO} subsequently proved a draw on the countably infinite complete $3$-uniform hypergraph for the target obtained by adjoining the same new vertex to every edge of $K_{2,t+1}(t-2)$, for each $t\ge 3$. They also pointed to the underlying graphs as candidates for a draw on one board. We confirm this for every $t\ge 4$.

\begin{theorem}\label{thm:main}
For every integer $t\ge 4$, the game $R(K_\infty,K_{2,t+1}(t-2))$ is a draw.
\end{theorem}

For the finite board we obtain an explicit lower bound on the
number of moves of $\Pone$.

\begin{theorem}\label{thm:finite}
For all integers $t\ge 4$ and $n\ge 6t$, $L(K_n,K_{2,t+1}(t-2))\ge n-3$.
\end{theorem}

Theorem~\ref{thm:main} answers the question of Hefetz et al.\ in the affirmative. In particular, the analogue of Beck's question for general target graphs has a negative answer, and Theorem~\ref{thm:finite} gives a quantitative form of this statement on finite boards. By the compactness argument mentioned above, Theorem~\ref{thm:finite} implies Theorem~\ref{thm:main}, but its proof builds on our strategy for $K_\infty$.

The key to the strategy in~\cite{AGXY} was that $\Ptwo$ could move first on the second board, where no edge claimed by $\Pone$ could be part of a copy of the connected target containing the first edge of $\Pone$. On one board, an edge which $\Pone$ claims in order to block $\Ptwo$ may at the same time be useful for his own copy of the target.

As in~\cite{AGXY}, $\Ptwo$ first builds a star and then tries to join a new vertex to $t$ of its leaves. Once he reaches a suitable position, he can threaten to win in every subsequent round unless he can win immediately. The choice of leaves depends on the graph that $\Pone$ has built. A potential function tells $\Ptwo$ when to interrupt the construction to defend. We also show how $\Ptwo$ can prevent a win by $\Pone$ if the construction is delayed indefinitely.

In Section~\ref{sec:proof} we give the drawing strategy on $K_\infty$.
In Section~\ref{sec:finite} we adapt it to $K_n$.
A key observation is that if $\Pone$ wins in fewer than $n-3$
moves, then his graph must have at least $t+3$ tree components
throughout the game. These components supply vertices for the
strategy even when no unused vertex is left.

\section{A drawing strategy for \texorpdfstring{$\Ptwo$}{P2}: Proof of Theorem~\ref{thm:main}}\label{sec:proof}

Throughout this section, $t\ge 4$ is a fixed integer, $H=K_{2,t+1}(t-2)$, so that $e(H)=3t$, and the board is $K_\infty$. Since $\Ptwo$ has no winning strategy by the strategy-stealing argument, it suffices to describe a strategy for $\Ptwo$ which prevents $\Pone$ from ever completing a copy of $H$.

\subsection{Terminology and three lemmas}\label{sec:prelim}

At any moment of the game, \emph{$P_i$'s graph} has vertex set $V(K_\infty)$ and consists of the edges claimed by $P_i$ so far. Degrees and common neighbors are understood at that moment. A vertex is \emph{unused} if no claimed edge is incident with it. A player is \emph{in check} if the opponent can complete $H$ by claiming a currently unclaimed edge. The two vertices in the part of size two of $K_{2,t+1}$ are the \emph{cores} of $H$. They have $t+1$ common neighbors, every edge of $H$ is incident with exactly one core, and $H$ has $2t-1$ vertices other than its cores. A \emph{threat} is a copy of $H$ in $K_\infty$ such that $\Pone$ has claimed all its edges but one, and the remaining edge is unclaimed. Thus $\Ptwo$ is in check if and only if there is a threat. For an integer $k\ge 0$, a vertex is \emph{$k$-safe} if it has at most $k$ common neighbors with every other vertex in $\Pone$'s graph. A $(t-1)$-safe vertex is called \emph{safe}; in other words, a vertex is safe if it is not a core of any $\Pone$-owned $K_{2,t}$.

\begin{lemma}\label{lem:threat}
The following statements hold at every moment of the game.
\begin{enumerate}[label=\textup{(\roman*)}, nosep]
\item A threat contains exactly $3t-1$ edges of $\Pone$, and its two cores have at least $t$ common neighbors in $\Pone$'s graph. So neither core is safe, and an edge of $\Pone$ both of whose ends are safe belongs to no threat.
\item If $\Pone$ claims an edge, then every $k$-safe vertex is $(k+1)$-safe afterwards.
\item If, in addition, an end $w$ of this edge was incident with no edge of $\Pone$ before, then $w$ is $1$-safe afterwards, and every vertex which was $k$-safe for some $k\ge 1$ is still $k$-safe.
\end{enumerate}
\end{lemma}

\begin{proof}
(i) The unclaimed edge of a threat is incident with at most one of the $t+1$ common neighbors which its cores have in this copy of $H$. So the cores have at least $t$ common neighbors in $\Pone$'s graph, and neither of them is safe. The last assertion holds because every edge of $H$ is incident with a core.
(ii) Let $e$ be the claimed edge. If $w$ becomes a common neighbor of two vertices $z,z'$, then one of $wz,wz'$ is $e$, so $w$ is the end of $e$ outside $\{z,z'\}$. Hence every pair of vertices gains at most one common neighbor.
(iii) After the move, $w$ has only one neighbor in $\Pone$'s graph. Hence $w$ has at most one common neighbor with any vertex, and $w$ is not a common neighbor of two vertices. By the argument for (ii), a new common neighbor of two vertices different from $w$ could only be $w$, so there is none.
\end{proof}

The next lemma describes how $\Ptwo$ eventually forces a draw. We call this the \emph{forcing procedure}.

\begin{lemma}\label{lem:forcing}
Suppose that it is $\Ptwo$'s turn, that he is not in check, and that there are two distinct vertices $a,b$ such that
\textup{(F1)} $a$ and $b$ have at least $t$ common neighbors in $\Ptwo$'s graph,
\textup{(F2)} one of $a,b$ has at least $2t-2$ neighbors other than $a,b$ in $\Ptwo$'s graph, and
\textup{(F3)} $a$ is safe.
Then $\Ptwo$ can continue so that $\Pone$ never completes $H$. At each turn he claims $bw$ for an unused vertex $w$, unless he can complete $H$.
\end{lemma}

\begin{proof}
Suppose that $\Ptwo$ cannot win immediately. Choose a set $T$ of $t$ common neighbors of $a,b$ in $\Ptwo$'s graph, and let $h\in\{a,b\}$ satisfy (F2). The vertex $h$ has at least $(2t-2)-t=t-2$ neighbors outside $T\cup\{a,b\}$ in that graph. Choose $t-2$ of them as a set $T'$.

Now $\Ptwo$ claims $bw$ for an unused vertex $w$. If he also claimed $aw$, then $T\cup\{w\}$ would give the $t+1$ common neighbors of $a,b$, and the edges from $h$ to $T'$ would give the $t-2$ pendant edges. This works whether $h=a$ or $h=b$.

Since $\Ptwo$ was not in check, $\Pone$ cannot win immediately. He must therefore claim $aw$ to avoid losing on the next move. Conditions (F1) and (F2) persist, and Lemma~\ref{lem:threat}(iii) shows that both $a$ and $w$ are safe. Any new threat would have to contain $aw$, which is impossible by Lemma~\ref{lem:threat}(i). Thus all hypotheses hold again.
\end{proof}

Let $x,y$ be two distinct vertices. An edge is a \emph{core edge} of $\{x,y\}$ if exactly one of its ends lies in $\{x,y\}$. For $z\notin\{x,y\}$, the core edges $xz$ and $yz$ are \emph{complementary} to each other. Every edge of a copy of $H$ with cores $x,y$ is a core edge of $\{x,y\}$. A vertex $z\notin\{x,y\}$ is \emph{open} for $\{x,y\}$ if $\Pone$ has claimed exactly one of $xz,yz$ and the other one is unclaimed. Let $c(x,y)$ be the number of common neighbors of $x$ and $y$ in $\Pone$'s graph, let $q(x,y)$ be the number of vertices which are open for $\{x,y\}$, and define the \emph{potential} $p(x,y)=2c(x,y)+q(x,y)$.

\begin{lemma}\label{lem:potential}
Let $x,y$ be two distinct vertices.
\begin{enumerate}[label=\textup{(\roman*)}, nosep]
\item A move of $\Ptwo$ does not increase $p(x,y)$. A move of $\Pone$ increases $p(x,y)$ by at most one, and it does so only if it is a core edge of $\{x,y\}$ whose complementary edge does not belong to $\Ptwo$.
\item If there is a threat with cores $x,y$, then $p(x,y)\ge 2t+1$.
\item If $p(x,y)=2t+1$, then some vertex is open, and if $\Ptwo$ claims the complementary edge at an open vertex, then $p(x,y)=2t$ afterwards. We call such a move a \emph{block at $\{x,y\}$}.
\item If at most $t-1$ edges of $\Pone$ are not core edges of $\{x,y\}$, then every vertex outside $\{x,y\}$ is safe. Hence every threat has cores $x,y$, and $\Ptwo$ is not in check if moreover $p(x,y)\le 2t$.
\end{enumerate}
\end{lemma}

\begin{proof}
(i) Only core edges of $\{x,y\}$ affect $p(x,y)$. Suppose that $\Pone$ claims $xz$ with $z\ne y$. If $yz$ belongs to $\Pone$, then $z$ was open and becomes a common neighbor. If $yz$ is unclaimed, then $z$ becomes open. If $yz$ belongs to $\Ptwo$, nothing changes. A move of $\Ptwo$ can only turn an open vertex into a vertex which is not open.
(ii) If the unclaimed edge of the threat is a pendant edge, then $c(x,y)\ge t+1$. Otherwise it joins a core to a vertex which is open, and $c(x,y)\ge t$.
(iii) Here $q(x,y)=p(x,y)-2c(x,y)$ is odd, so some vertex is open. Claiming the complementary edge at an open vertex decreases $q(x,y)$ by one and does not change $c(x,y)$.
(iv) Suppose that $z\notin\{x,y\}$ and $z'\ne z$ have a set $N$ of $t$ common neighbors in $\Pone$'s graph. If $z'\in\{x,y\}$, say $z'=x$, then the edges $zd$ with $d\in N\setminus\{y\}$, together with $xy$ if $y\in N$, are $t$ edges of $\Pone$ which are not core edges of $\{x,y\}$. If $z'\notin\{x,y\}$, then at most four of the $2t$ edges between $\{z,z'\}$ and $N$ have an end in $\{x,y\}$, and the other $2t-4\ge t$ are not core edges of $\{x,y\}$. The remaining assertions follow from Lemma~\ref{lem:threat}(i) and from part (ii).
\end{proof}

\subsection{The strategy}\label{sec:strategy}

Two or more edges \emph{form a star} if they share a vertex, its \emph{center}; their other ends are its \emph{leaves}. A graph is a star if its edges form a star. Let $e_1$ denote the first edge claimed by $\Pone$.

\begin{strategy}\label{str:main}
After each move of $\Pone$, provided that the game has not ended, $\Ptwo$ first checks whether a currently unclaimed edge completes $H$ for him. If so, he claims it and wins. Otherwise he uses the following rules.
\begin{description}[leftmargin=1.5em, labelindent=0em, itemsep=2pt, topsep=3pt]
\item[Stage 1 (the star).] In round $1$ he claims an edge $f_1$ both of whose ends are unused. After the second move of $\Pone$, let $u$ be an end of $f_1$ which is incident with no edge of $\Pone$, and let $\ell_1$ be the other end. In each round $i\in\{2,\dots,2t-2\}$ he claims an edge $u\ell_i$. If the edges of $\Pone$ form a star which has a leaf $\ell\notin\{u,\ell_1,\dots,\ell_{i-1}\}$ that is not an end of $e_1$, then $\ell_i$ is such a leaf; otherwise $\ell_i$ is an unused vertex. Let $L=\{\ell_1,\dots,\ell_{2t-2}\}$, let $Q$ be $\Pone$'s graph immediately after his $(2t-1)$-th move, fix a vertex $x$ of maximum degree in $Q$, and put $S=N_Q(x)$ and $J=S\cap L$.
\item[Stage 2 (the links).] After the $(2t-1)$-th move of $\Pone$, $\Ptwo$ chooses an unused vertex $v$. The edges $v\ell$ with $\ell\in L$ are called \emph{links}. From now on, a pair $\{y,z\}$ of vertices different from $v$ is a \emph{potential core pair} if every edge of $\Pone$ is a core edge of $\{y,z\}$ and at most $2t-1$ vertices outside $\{y,z\}$ are incident with edges of $\Pone$. In rounds $2t-1$ and $2t$ he claims a link. Whenever he claims a link, in this stage or later, he chooses it by the first applicable rule.
\begin{enumerate}[label=\textup{(L\arabic*)}, nosep]
\item (Only for his first and second link.) If there is a potential core pair, and some vertex $\ell\in L$ belongs to all potential core pairs while $v\ell$ is unclaimed, he claims $v\ell$.
\item (Only if $d_Q(x)\ge 2t-2$.) If this is his first link and $x\in L$, he claims $vx$. In all other cases he claims an unclaimed link $v\ell$ with $\ell\in J$; if there is no such link, this rule does not apply.
\item (Only if $d_Q(x)\le 2t-3$ and some vertex different from $u$ has at least $t-2$ common neighbors with $u$ in $Q$.) Before choosing his first link, he fixes such a vertex $r$ and a set $D$ of $t-2$ common neighbors of $u$ and $r$ in $Q$ for the rest of the game. The $2t-4$ edges of $Q$ between $\{u,r\}$ and $D$ are \emph{marked}, and the other three edges of $Q$ are \emph{unmarked}. A pair of vertices of $L$ is \emph{forbidden} if some vertex is joined to both of them by unmarked edges. His first link is $vr$ if $r\in L$. If $r\notin L$ and there are three forbidden pairs, his first link is $v\ell$ for a vertex $\ell$ which lies in two of them. For a later link, if $\Pone$ has just claimed a link $v\ell$ and there is a forbidden pair $\{\ell,\ell'\}$ with $v\ell'$ unclaimed, he claims $v\ell'$. In all other situations this rule does not apply.
\item Otherwise he claims an arbitrary unclaimed link.
\end{enumerate}
\item[Stage 3.] The move with which $\Pone$ answers the $j$-th link is called his \emph{$j$-th reply}. After the second reply, $\Ptwo$ continues as described in Section~\ref{sec:caseA} if there is a potential core pair at this moment (\emph{Case~A}), and as described in Sections~\ref{sec:caseB} and~\ref{sec:even} otherwise (\emph{Case~B}).
\end{description}
\end{strategy}

Since the edges $u\ell$ with $\ell\in L$ belong to $\Ptwo$, no vertex of $L$ is ever a neighbor of $u$ in $\Pone$'s graph. If $\Ptwo$ owns $t$ links, then (F1) and (F2) of Lemma~\ref{lem:forcing} hold for $\{a,b\}=\{u,v\}$, so it remains to reach a turn at which he is not in check and $u$ or $v$ is safe. A pair which is not a potential core pair at some moment is not one at any later moment, and if all edges of $\Pone$ lie in a copy of $H$ whose cores $y,z$ are different from $v$, then $\{y,z\}$ is a potential core pair.

The analysis is organized as follows. Claims~\ref{cl:star} and~\ref{cl:pcp} deal with Stages~1 and~2, and Section~\ref{sec:caseA} with Case~A. In Case~B, either $\Ptwo$ obtains $t$ links (Section~\ref{sec:caseB}), or both players obtain $t-1$ links (Section~\ref{sec:even}, with separate arguments for $d_Q(x)\le 2t-3$ and for $d_Q(x)\ge 2t-2$). In every branch, $\Ptwo$ either wins, or reaches the hypotheses of Lemma~\ref{lem:forcing}, or keeps making moves after each of which he is not in check.

\begin{claim}\label{cl:star}
Stage~1 can be carried out, and the following statements hold.
\begin{enumerate}[label=\textup{(\alph*)}, nosep]
\item No vertex of $L\cup\{u\}$ is an end of $e_1$, and $d_Q(u)\le 2t-3$.
\item If $Q$ is a star, then its center is $x$, we have $x\notin L$, and $|J|\ge 2t-4$.
\item $\Ptwo$ is not in check at any moment up to the second reply.
\end{enumerate}
\end{claim}

\begin{claimproof}
By the choice of $f_1$, it is disjoint from $e_1$, so one of its ends is incident with no edge of $\Pone$ after his second move. If $\ell_i$ is a leaf of the star formed by the edges of $\Pone$, then the center of this star lies on the first two edges of $\Pone$ and is therefore different from $u$. So $u\ell_i$ is unclaimed. The leaves avoid $e_1$ by the rule, and the first two edges of $\Pone$ avoid $u$. This proves (a). For (c), note that $\Pone$ owns at most $2t+1<3t-1$ edges up to his second reply.

(b) The center of $Q$ has degree $2t-1$ and hence is $x$. As $x$ is an end of $e_1$, we have $x\notin L$ by (a). Let $\varepsilon=1$ if $u\in S$ and $\varepsilon=0$ otherwise. When $\ell_i$ is chosen, $2\le i\le 2t-2$, the $i$ edges of $\Pone$ form a star with center $x$ and leaves in $S$, and $i-1$ of these leaves lie outside $e_1$. If one of them, other than $u$, is not among $\ell_1,\dots,\ell_{i-1}$, then $\ell_i\in S$. Otherwise at least $i-1-\varepsilon$ of the vertices $\ell_1,\dots,\ell_{i-1}$ lie in $S$. By induction, at least $i-1-\varepsilon$ of the vertices $\ell_1,\dots,\ell_i$ lie in $S$ for every $i$, and thus $|J|\ge 2t-3-\varepsilon$.
\end{claimproof}

\begin{claim}\label{cl:pcp}
Potential core pairs have the following properties.
\begin{enumerate}[label=\textup{(\alph*)}, nosep]
\item Every potential core pair contains $x$, and at most one of its vertices lies in $L$.
\item After the first reply there is at most one potential core pair.
\item If there are at least two potential core pairs when $v$ is chosen, and the first reply is incident with $v$, then no potential core pair exists after the first reply.
\item If $\{x,y\}$ is a potential core pair after the second reply, then it is the only one, and $\Ptwo$ owns every link $v\ell$ with $\ell\in\{x,y\}$.
\end{enumerate}
\end{claim}

\begin{claimproof}
(a) All $2t-1$ edges of $Q$ are core edges of a potential core pair $\{y,z\}$. The degrees of $y$ and $z$ in $Q$ therefore sum to $2t-1$, so at least one of them has degree at least $t$. Every vertex outside $\{y,z\}$ can be adjacent only to $y$ and $z$, and hence has degree at most $2<t$. Thus $x\in\{y,z\}$. Moreover, one of $y,z$ is an end of $e_1$ and does not lie in $L$ by Claim~\ref{cl:star}(a).

(b) Let $\{x,y\}$ be a potential core pair when $\Pone$ owns $2t$ edges. At most $2t-1$ of them are incident with $x$, and all others are incident with $y$. If at least two edges miss $x$, then $y$ is their common end. If only one edge $e$ misses $x$, then the $2t-1$ neighbors of $x$ are all the vertices outside $\{x,y\}$ which are incident with edges of $\Pone$, so $y$ is the end of $e$ which is not a neighbor of $x$. In both cases $y$ is determined.

(c) Let $\{x,y\}$ and $\{x,y'\}$ be two distinct potential core pairs when $v$ is chosen. Every edge of $Q$ which misses $x$ is incident with $y$ and $y'$. Indeed, it must meet each pair in exactly one end. Thus the only possible edge missing $x$ is $yy'$. Neither $xy$ nor $xy'$ can occur, since each has both ends in one of the pairs.

If $yy'\notin E(Q)$, all $2t-1$ edges form a star centered at $x$. The vertices outside $\{x,y\}$ incident with these edges are precisely the $2t-1$ leaves. If $yy'\in E(Q)$, the other $2t-2$ edges form a star centered at $x$ with neither $y$ nor $y'$ among its leaves. In this case the vertices counted outside $\{x,y\}$ are the $2t-2$ leaves and $y'$.

By (a), this count applies to every potential core pair present when $v$ is chosen. The vertex $v$ is unused and is excluded from every pair by definition. A first reply at $v$ therefore adds a new vertex to each count, exceeding the bound of $2t-1$. No new potential core pair can arise.

(d) Uniqueness follows from (b). If $\{x,y\}\cap L$ is empty, there is no link to consider. Otherwise, by (a), this intersection consists of a single vertex $\ell$. Since $\{x,y\}$ survives the second reply, it was a potential core pair at both link choices in Stage~2. If it was the only one when $v$ was chosen, then $v\ell$ is the first link by (L1) and (a).

Now suppose there were several pairs when $v$ was chosen and $\Ptwo$ did not take $v\ell$ first. By (c), the first reply must miss $v$, since $\{x,y\}$ survives. Thus $v\ell$ is still unclaimed when $\Ptwo$ chooses his second link. By (b), $\{x,y\}$ is now the unique pair, so (L1) requires him to claim $v\ell$.
\end{claimproof}

\subsection{Case A: a potential core pair exists after the second reply}\label{sec:caseA}

Let $\{x,y\}$ be the unique pair given by Claim~\ref{cl:pcp}(d). We keep $x,y$ fixed even if $\{x,y\}$ later ceases to be a potential core pair. At each of his turns, $\Ptwo$ uses the first applicable rule in the following list.
\begin{enumerate}[label=\textup{(A\arabic*)}, nosep]
\item If $p(x,y)=2t+1$, he blocks at $\{x,y\}$.
\item If he owns fewer than $t$ links, he claims a link.
\item He starts the forcing procedure of Lemma~\ref{lem:forcing} with $a=v$ and $b=u$.
\end{enumerate}

Let $F$ be the set of edges of $\Pone$ that are not core edges of
$\{x,y\}$, and let $\kappa$ be the number of links owned by $\Ptwo$.
By Claim~\ref{cl:pcp}(d), $\Ptwo$ already owns all links that are
core edges of $\{x,y\}$. Thus every link of $\Pone$ belongs to $F$,
and no block in (A1) can be a link.

We claim that, at the start of each turn of $\Ptwo$ before the forcing procedure,
\begin{equation}\label{eq:turn}
 p(x,y)\le 2t+1,\qquad |F|\le \kappa-1,\qquad
 p(x,y)=2t+1\ \Longrightarrow\ |F|\le \kappa-2.
\end{equation}
Initially $\kappa=2$ and $F=\emptyset$. Each unit of $p(x,y)$ accounts
for a distinct edge of $\Pone$, who owns $2t+1$ edges, so
\eqref{eq:turn} holds.

Suppose \eqref{eq:turn} holds. A block in (A1) lowers the potential
to $2t$ and leaves $|F|\le \kappa-2$. If (A2) applies, at least
$(2t-2)-\kappa-(\kappa-1)\ge 1$ links are unclaimed, since $\kappa\le t-1$.
Claiming one increases $\kappa$ by one and cannot increase the potential.
Thus immediately after either move, with $\kappa$ denoting its new value,
\begin{equation}\label{eq:after}
                 p(x,y)\le 2t,\qquad |F|\le \kappa-2.
\end{equation}
Since $\kappa\le t$, Lemma~\ref{lem:potential}(iv) shows that $\Ptwo$
is not in check. The next move of $\Pone$ can increase each of
$p(x,y)$ and $|F|$ by at most one, and it cannot increase both,
by Lemma~\ref{lem:potential}(i). This proves \eqref{eq:turn}
at the next turn.

If (A3) is reached, then $\kappa=t$, $p(x,y)\le 2t$ and $|F|\le t-1$.
By Lemma~\ref{lem:potential}(iv), $\Ptwo$ is not in check and $v$
is safe, since $v\notin\{x,y\}$. The $t$ links give (F1), and
the star at $u$ gives (F2). Hence Lemma~\ref{lem:forcing} applies
with $a=v$ and $b=u$. If (A3) is never reached, \eqref{eq:after}
already prevents $\Pone$ from winning.

\subsection{Case B: no potential core pair exists after the second reply}\label{sec:caseB}

In this case $\Ptwo$ claims a link in every round until he owns $t$ links or no link is unclaimed. After the $j$-th reply he owns $j$ links and $\Pone$ owns at most $j$ of the $2t-2$ links. Hence he fails to obtain $t$ links only if the first $t-1$ replies are all links. This situation, the \emph{even split}, is treated in Section~\ref{sec:even}. Up to the $(t-1)$-th reply, $\Pone$ owns at most $3t-2$ edges, so $\Ptwo$ is not in check.

Suppose now that $\Ptwo$ owns $t$ links, and consider the position after the $t$-th reply. Then $\Pone$'s graph consists of $Q$ and the $t$ replies, and $\Ptwo$ proceeds as follows.
\begin{enumerate}[label=\textup{(B\arabic*)}, nosep]
\item If he is in check, he blocks at $\{x,v\}$. He keeps blocking at $\{x,v\}$ as long as $p(x,v)=2t+1$ at his turn, and then starts the forcing procedure with $a=u$ and $b=v$.
\item If he is not in check and a link is unclaimed, he claims it.
\item Otherwise he starts the forcing procedure, where $a\in\{u,v\}$ is safe and $b$ is the other vertex.
\end{enumerate}

\emph{Rule} (B1). Let $y,z$ be the cores of a threat. The threat contains all $3t-1$ edges of $\Pone$, so $\{y,z\}$ would be a potential core pair, contrary to the assumption of Case~B, unless $v\in\{y,z\}$. So let $z=v$. No edge of $Q$ is incident with $v$. Hence $Q$ is a star with center $y=x$, and $S$ is the set of the $2t-1$ vertices of the threat other than its cores. As the edges between $x$ and $S$ belong to $Q$, every reply joins $v$ to a vertex of $S$. Thus all edges of $\Pone$ are core edges of $\{x,v\}$, we have $c(x,v)=t$, and the open vertices are the vertices $s\in S$ for which $vs$ is unclaimed.

By Claim~\ref{cl:star}(b), $x\notin L$ and $|J|\ge 2t-4$. When $v$ was chosen, all pairs $\{x,y'\}$ with $y'\notin S\cup\{x,v\}$ were potential core pairs, and they have only $x$ in common. So (L1) did not apply to the first link, and by Claim~\ref{cl:pcp}(c) there was no potential core pair after the first reply. Thus (L2) directs $\Ptwo$ to choose a link ending in $J$ whenever one is available. Before his $i$-th link, for $i\le t-2$, only $2(i-1)\le 2t-6<|J|$ edges at $v$ have been claimed. Hence his first $t-2$ links all end in $J$. Therefore at most $(2t-1)-t-(t-2)=1$ vertex is open, and $p(x,v)=2t+1$ by Lemma~\ref{lem:potential}(ii). So $\Ptwo$ can block at $\{x,v\}$.

We record one further consequence for the finite board. At this
point all links have been claimed. Indeed, since one vertex of $S$
is open, exactly $t-2$ of the $t$ links of $\Ptwo$ end in $J$.
Thus his last two links end outside $J$. By (L2) no link ending
in $J$ was still available when he chose the first of these two,
and $|L\setminus J|\le 2$ by Claim~\ref{cl:star}(b).
Consequently $\Pone$ owns the other $t-2$ links.

As long as he blocks, every move of $\Pone$ between two blocks increases $p(x,v)$ from $2t$ to $2t+1$ and is therefore a core edge of $\{x,v\}$. So after each block, all edges of $\Pone$ are core edges of $\{x,v\}$ and $p(x,v)=2t$, and $\Ptwo$ is not in check by Lemma~\ref{lem:potential}(iv). If the blocks continue indefinitely, this prevents $\Pone$ from ever winning. At the first turn with $p(x,v)\le 2t$, at most one edge of $\Pone$ is not a core edge of $\{x,v\}$. Then, by Lemma~\ref{lem:potential}(iv), $\Ptwo$ is not in check and $u$ is safe; note that $u\ne x$ by Claim~\ref{cl:star}(a). So Lemma~\ref{lem:forcing} applies.

\emph{Rule} (B2). After this move, $u$ and $v$ have $t+1$ common neighbors in $\Ptwo$'s graph, and $u$ has $t-3$ further neighbors. As $\Ptwo$ was not in check, $\Pone$ cannot complete $H$ with his next move, and then $\Ptwo$ wins by claiming $uw$ for an unused vertex $w$.

\emph{Rule} (B3). Now $\Pone$ owns the other $t-2$ links, $\Ptwo$ is not in check, and we have to show that $u$ or $v$ is safe. Suppose that $v$ has at least $t$ common neighbors with some vertex $z$ in $\Pone$'s graph. Every edge of $\Pone$ at $v$ is a reply. Hence all $t$ replies are incident with $v$, their other ends are the common neighbors of $v$ and $z$, and these vertices are joined to $z$ by edges of $Q$. Among them are the $t-2$ ends of the links of $\Pone$. So $d_Q(z)\ge t$, and $z$ has at least $t-2$ neighbors in $L$ in the graph $Q$. Suppose that $u$ also has at least $t$ common neighbors with some vertex $z'\ne u$. Every edge $u\ell$ with $\ell\in L$ has belonged to $\Ptwo$ since Stage~1. Thus $u$ has no neighbor in $L$ in $\Pone$'s graph, now or at any later turn. As $v$ has only two neighbors outside $L$ in this graph, $u$ and $v$ have at most two common neighbors. In particular, $z'\ne v$.

All replies meet $v$, so only $v$ could have become a new common neighbor of $u,z'$. Hence $u$ and $z'$ have at least $t-1$ common neighbors in $Q$. Choose $t-1$ of them and call this set $M$. The $2t-2$ edges from $\{u,z'\}$ to $M$ contribute degree two at each vertex in $M$ and zero at all other vertices outside $\{u,z'\}$. Just one edge of $Q$ remains, so
$d_Q(w)\le 2+1=3<t\le d_Q(z)$ for all $w\notin\{u,z'\}$, hence $z\in\{u,z'\}$. But $u$ has no neighbor in $L$, and $z'$ has at most one neighbor in $L$ in $Q$, because $M\cap L=\emptyset$. This contradicts $t-2\ge 2$. Thus at least one of $u,v$ is safe. Since $\Ptwo$ owns $t$ links and is not in check, Lemma~\ref{lem:forcing} justifies (B3).

\subsection{Case B: the even split}\label{sec:even}

Now both players own $t-1$ links. Let $L_i$ be the set of vertices $\ell\in L$ such that $v\ell$ belongs to $P_i$. Then $\Pone$'s graph is $\Qp=Q\cup\{v\ell:\ell\in L_1\}$. It has $3t-2$ edges, and all edges claimed at $v$ are links. The vertices $u,v$ have only $t-1$ common neighbors in $\Ptwo$'s graph, namely the vertices of $L_2$, and $\Ptwo$ tries to obtain one more as follows. Let $\{a,b\}=\{u,v\}$, in an order specified below. He claims an edge $bw_1$. If $\Pone$ answers $aw_1$, he claims $bw_2$, and so on. The edges $bw_i$ are called \emph{probes}. The vertex $w_i$ is unused when it is chosen, with one exception for $w_1$ in Case~2. We say that $\Pone$ \emph{accepts} the probe $bw_i$ if his next move is $aw_i$, and that he \emph{declines} it otherwise. When $\Pone$ declines a probe $bw_i$, $\Ptwo$ claims $aw_i$, and from then on (F1) and (F2) hold. We denote by $g_1$ the move with which $\Pone$ declines a probe and by $g_2,g_3,\dots$ his subsequent moves.

\begin{claim}\label{cl:even}
The following statements hold in the even split.
\begin{enumerate}[label=\textup{(\alph*)}, nosep]
\item The neighbors of $u$ in $\Qp$ are its neighbors in $Q$. For $z\notin\{u,v\}$, the common neighbors of $u$ and $z$ in $\Qp$ are their common neighbors in $Q$, and $u,v$ have no common neighbor in $\Qp$.
\item If at least $3t-3$ edges of $\Qp$ are core edges of $\{y,z\}$, then $\{y,z\}=\{x,v\}$ and $d_Q(x)\ge 2t-2$.
\item Suppose $a,w_1,\dots,w_j$ are $(t-3)$-safe immediately after $\Pone$ accepts the first $j$ probes (at the even split if $j=0$). Then $\Ptwo$ is not in check. Moreover, after each of the next two moves of $\Pone$, $a$ is safe and every threat has cores $x,v$. If $d_Q(x)\le 2t-3$, there is no threat.
\end{enumerate}
\end{claim}

\begin{claimproof}
(a) No link is incident with $u$, and no edge of $Q$ is incident with $v$. Moreover, the neighbors of $v$ in $\Qp$ lie in $L$.

(b) At most one edge of $\Qp$ is not a core edge of $\{y,z\}$. If $v\in\{y,z\}$, say $z=v$, then at least $2t-2$ edges of $Q$ are incident with $y$. So $y=x$, since two vertices of degree at least $2t-2$ would require $4t-5>2t-1$ edges. Suppose that $v\notin\{y,z\}$. At least $t-2\ge 2$ of the links in $\Qp$ are core edges of $\{y,z\}$, and their ends in $L_1$ lie in $\{y,z\}$. This is only possible if $t=4$, $\{y,z\}\subseteq L_1$, and the third link is the only edge of $\Qp$ which is not a core edge of $\{y,z\}$. But then $e_1$ is a core edge of $\{y,z\}$ and has an end in $L$, contrary to Claim~\ref{cl:star}(a).

(c) By Lemma~\ref{lem:threat}(ii), the vertices $a,w_1,\dots,w_j$ are safe now and after each of the next two moves of $\Pone$. By Lemma~\ref{lem:threat}(i), no threat contains an edge $aw_i$. Hence a threat would contain $3t-1$ edges of $\Qp$ now, which is impossible, and it contains at least $3t-3$ edges of $\Qp$ after one or two further moves of $\Pone$. In the latter case (b) applies, as all edges of a threat are core edges of its pair of cores.
\end{claimproof}

If $a$ is $(t-3)$-safe at the moment of the even split and all vertices $w_i$ are unused when they are chosen, then the hypothesis of Claim~\ref{cl:even}(c) holds whenever $\Pone$ has accepted all probes made so far. Indeed, by Lemma~\ref{lem:threat}(iii), accepting $bw_i$ keeps $a,w_1,\dots,w_{i-1}$ $(t-3)$-safe and makes $w_i$ $1$-safe. If every probe is accepted and the safety hypothesis persists, Claim~\ref{cl:even}(c) keeps $\Ptwo$ out of check before every probe. Claiming a probe cannot create a threat for $\Pone$, so $\Pone$ never wins in this case. In discussing $g_1$ and $g_2$ below we suppose that a probe is eventually declined.

\paragraph{Case 1: $d_Q(x)\le 2t-3$.} Here $a$ is a vertex among $u,v$ which is $(t-3)$-safe at the moment of the even split, all probes use unused vertices, and $\Ptwo$ starts the forcing procedure after $g_2$. By Claim~\ref{cl:even}(c), he is not in check as long as $\Pone$ accepts the probes, there is no threat after $g_1$ and after $g_2$, and $a$ is safe after $g_2$. So $\Pone$ never completes $H$, and Lemma~\ref{lem:forcing} applies after $g_2$. It remains to show that $a$ exists. This is the purpose of rule (L3).

\begin{claim}\label{cl:case1}
In Case~1, one of the vertices $u,v$ is $(t-3)$-safe at the moment of the even split.
\end{claim}

\begin{claimproof}
If $u$ is $(t-3)$-safe in $\Qp$, we are done. Otherwise Claim~\ref{cl:even}(a) gives a vertex distinct from $u$ with at least $t-2$ common neighbors with $u$ in $Q$. Let $r$ and $D$ be those chosen in (L3). We show that $v$ is $1$-safe. First, no potential core pair $\{y,z\}$ contains a vertex of $L$. If $u$ is in such a pair, the other member must lie on $e_1$, since $e_1$ misses $u$. Both members then lie outside $L$ by Claim~\ref{cl:star}(a). If $u$ is outside the pair, all its neighbors in $Q$ must belong to the pair. There are at least $t-2\ge2$ of them, so they exhaust the pair, and none lies in $L$. Thus (L1) never applied, and the degree bound in Case~1 excludes (L2).

Suppose that some vertex $z\ne v$ has two common neighbors $\ell,\ell'$ with $v$ in $\Qp$. Then $\ell,\ell'\in L_1$, and $z\ell,z\ell'$ are edges of $Q$. A marked edge can meet $L$ only in $r$, because $D\subseteq N_Q(u)$ and $N_Q(u)\cap L=\emptyset$. Moreover $r\notin L_1$, since $vr$ is the first link of $\Ptwo$ if $r\in L$. So $z\ell,z\ell'$ are unmarked, and $\{\ell,\ell'\}$ is a forbidden pair contained in $L_1$. It remains to show that there is no such pair.

The forbidden pairs are the pairs of ends, both in $L$, of the paths with two edges in the graph formed by the three unmarked edges. Each two-edge path comes from a pair of intersecting unmarked edges, so there are at most three paths. If at most one pair of edges intersects, there is at most one forbidden pair. We consider the other two possibilities.

If exactly two of the three pairs of edges intersect, the remaining pair consists of disjoint edges. The third edge meets both, so the graph is a path $s_1s_2s_3s_4$. The only possible forbidden pairs are $\{s_1,s_3\}$ and $\{s_2,s_4\}$, which are disjoint.

If all three edges intersect pairwise, they either have a common end or form a triangle. Indeed, given two edges $hs_1,hs_2$, the third edge either meets $h$ or must be $s_1s_2$. Let $W$ consist of the three leaves in the star case and the three vertices in the triangle case. In either case the forbidden pairs are exactly the two-element subsets of $W\cap L$, so their number is zero, one or three. Consequently, if there are exactly two forbidden pairs, then they are disjoint, and if there are three, then they are the three pairs on a three-element set.

If $r\in L$, then $e_1$ avoids $u$, $r$ and $L$ by Claim~\ref{cl:star}(a). Hence $e_1$ is unmarked and cannot be part of a two-edge path with both ends in $L$. Only the other two unmarked edges can witness a forbidden pair, so there is at most one.

Call a forbidden pair \emph{free} if both of its links are unclaimed. Call a pair \emph{covered} if $\Ptwo$ owns at least one of its two links. We prove by induction that immediately after each link of $\Ptwo$, every forbidden pair is either covered or free and the free pairs are pairwise disjoint.

After the first link of $\Ptwo$, all uncovered pairs are free because $\Pone$ has not yet played at $v$. If there are at most two forbidden pairs, disjointness follows from the classification above. If there are three, then $r\notin L$ and we may write $W=\{s_1,s_2,s_3\}$. By (L3) the first link, say $vs_1$, covers $\{s_1,s_2\}$ and $\{s_1,s_3\}$, leaving only $\{s_2,s_3\}$ free.

Suppose the assertion holds after a link of $\Ptwo$ and that $\Pone$ replies with $v\lambda$. At most one forbidden pair containing $\lambda$ was free just before the reply. If there was such a pair $\{\lambda,\mu\}$, the link $v\mu$ is still unclaimed. Every other forbidden pair containing $\lambda$ was already covered at its other end. Thus (L3) requires $\Ptwo$ to take $v\mu$, covering the only previously free pair affected by the reply. If no free pair contained $\lambda$, any choice of the next link preserves the assertion. This proves the induction.

Once $\Ptwo$ has taken $t-1$ links, only one link remains unclaimed before the last reply, so no pair is free. Every forbidden pair therefore meets $L_2$, contrary to $\{\ell,\ell'\}\subseteq L_1$. Thus $v$ is $1$-safe and hence $(t-3)$-safe.
\end{claimproof}

\paragraph{Case 2: $d_Q(x)\ge 2t-2$.} Here $a=u$ and $b=v$. Since $Q$ has $2t-1$ edges, it consists of the star with center $x$ and leaf set $S$, possibly with one further edge $e^*$ missing $x$. Also $x\ne u$ by Claim~\ref{cl:star}(a). Put $c_0=|S\cap L_1|$ and $\beta=|S\cap L_2|$. These numbers count the links ending in $J$ that belong to $\Pone$ and $\Ptwo$, respectively. We use them to determine when a probe at an unused vertex suffices.

\begin{claim}\label{cl:case2}
At the moment of the even split, the following statements hold in Case~2.
\begin{enumerate}[label=\textup{(\alph*)}, nosep]
\item The vertex $u$ is $1$-safe.
\item $x\notin L_1$, $c(x,v)=c_0$ and $p(x,v)=|S|+t-1-\beta$.
\item $\beta\ge c_0-1$, and $\beta\ge t-2$ if $Q$ is a star. Consequently, $p(x,v)\le 2t$ if $c_0\ge t-2$.
\item If $c_0\ge t-2$ and $p(x,v)=2t$, then there exists $s\in S\setminus(L\cup\{u\})$ such that the edge $e^*$, if present, is incident with neither $u$ nor $s$.
\end{enumerate}
\end{claim}

\begin{claimproof}
(a) This follows from Claim~\ref{cl:even}(a), since $Q$ contains no cycle of length four.

(b) If $x\in L$, then the first link of $\Ptwo$ is $vx$ by (L1) or (L2), in view of Claim~\ref{cl:pcp}(a). So $x\notin L_1$. In $\Qp$ we have $N_{\Qp}(x)=S$ and $N_{\Qp}(v)=L_1$. Thus the $c_0$ vertices in $S\cap L_1$ are precisely the common neighbors, and only vertices in $S\cup L_1$ can be open. For $\ell\in S\setminus L_1$, the edge $x\ell$ belongs to $\Pone$. The edge $v\ell$ belongs to $\Ptwo$ if $\ell\in L_2$ and is unclaimed if $\ell\notin L$, since all claimed edges at $v$ are links. This gives $|S|-c_0-\beta$ open vertices in $S$. For $\ell\in L_1\setminus S$, the edge $v\ell$ belongs to $\Pone$ but $x\ell\notin E(Q)$. Neither $x$ nor $\ell$ is $u$ or $v$, so $x\ell$ cannot belong to $\Ptwo$, whose edges all meet $u$ or $v$. Hence $x\ell$ is unclaimed, giving another $t-1-c_0$ open vertices. We obtain $p(x,v)=2c_0+(|S|-c_0-\beta)+(t-1-c_0)=|S|+t-1-\beta$.

(c) All replies are links, so the first reply is incident with $v$. If a potential core pair exists after the first reply, it was the only one when $v$ was chosen by Claim~\ref{cl:pcp}(c), and by (L1) and Claim~\ref{cl:pcp}(a) the first link of $\Ptwo$ ends at its vertex in $L$, if there is one. So (L1) does not apply to his second link, and from his second link on, $\Ptwo$ claims a link ending in $J$ whenever such a link is unclaimed. Let $i_0$ be the least $i\in\{2,\dots,t-1\}$ for which the $i$-th link of $\Ptwo$ does not end in $J$. If there is no such $i$, set $i_0=t$. After the first $i_0-1$ replies, all links ending in $J$ have been claimed. For $i_0<t$ this follows from the priority in (L2), and for $i_0=t$ it follows from the even split. Each link of $\Ptwo$ with index $2\le i<i_0$ ends in $J$, and $\Pone$ has made only $i_0-1$ replies. Since no further link can end in $J$, we have
$\beta\ge i_0-2$ and $c_0\le i_0-1$, and hence $\beta\ge c_0-1$.
The count $i_0-2$ omits the first link of $\Ptwo$, which need not end in $J$. If it does, then $\beta=i_0-1\ge c_0$. If $Q$ is a star, then $x\notin L$ and $|J|\ge2t-4$ by Claim~\ref{cl:star}(b). As in (B1), (L1) cannot apply to the first link, and before each of the first $t-2$ links of $\Ptwo$ at most $2(t-3)<|J|$ links have been claimed. Thus $\beta\ge t-2$. Finally, suppose $c_0\ge t-2$. For a star we have $|S|=2t-1$ and $\beta\ge t-2$. Otherwise $|S|=2t-2$ and $\beta\ge c_0-1\ge t-3$. In either case (b) gives $p(x,v)\le 2t$.

(d) Suppose that $c_0\ge t-2$ and $p(x,v)=2t$. By (b), we have $\beta=|S|-t-1$ and $|J|=c_0+\beta$. If $Q$ is a star, then $\beta=t-2$. Since $c_0\le |L_1|=t-1$, we have $|J|\le 2t-3$, so at least two vertices of $S$ lie outside $L$. We may take any such vertex different from $u$, as there is no edge $e^*$.

Suppose that $Q$ is not a star. Then $\beta=t-3$, and the inequalities $t-2\le c_0\le\beta+1$ force $c_0=t-2$. Thus $|J|=2t-5>0$ and $|S\setminus L|=3$. Since $\beta<c_0$, the count in (c) shows that the first link of $\Ptwo$ did not end in $J$. There are two ways this could have happened. If $x\in L$, then $e_1$ misses $x$ by Claim~\ref{cl:star}(a). Thus $e^*=e_1$, which also misses $u$. Moreover, $u\notin S$ since $ux$ belongs to $\Ptwo$. At most two of the three vertices of $S\setminus L$ lie on $e^*$, so we may choose $s$ among the others. If $x\notin L$, then (L2) would have chosen a link ending in the nonempty set $J$. Thus (L1) applied instead. The end $y\in L$ of the first link belonged to every potential core pair, as did $x$ by Claim~\ref{cl:pcp}(a). Hence $\{x,y\}$ was the unique pair. Since $e^*$ misses $x$, we have $e^*=yz$ for some $z$. Neither end is $u$, since $y\in L$ and $uy$ belongs to $\Ptwo$. Also $y\notin S$ because the first link missed $J$. Of the three vertices of $S\setminus L$, it therefore suffices to avoid $u$ and $z$ when choosing $s$.
\end{claimproof}

\emph{When $c_0\le t-3$.} All probes use unused vertices. By Claim~\ref{cl:case2}(a), $u$ is initially $1$-safe, so Claim~\ref{cl:even}(c) applies after any number of accepted probes. If a probe is declined, $u$ is safe after each of $g_1$ and $g_2$, and any threat must have cores $x,v$. The edges $uw_i$ from accepted probes miss both $x$ and $v$, and each further move of $\Pone$ adds at most one common neighbor. Thus after $g_i$, $c(x,v)\le c_0+i\le t-1$ for $i=1,2$. Lemma~\ref{lem:threat}(i) rules out a threat at either turn. Hence $\Ptwo$ can complete the declined probe after $g_1$ and start the forcing procedure after $g_2$.

\emph{When $c_0\ge t-2$.} The preceding count now allows $t$ common neighbors, so we control $p(x,v)$ instead. By Claim~\ref{cl:case2}(c), initially $p(x,v)\le 2t$. Our aim is to have $p(x,v)\le 2t-1$ immediately before $g_1$, so that even a move increasing the potential leaves it below the threshold for a threat.

If $p(x,v)=2t$, the first probe is $vs$ for a vertex $s$ as in Claim~\ref{cl:case2}(d). The only neighbor of $s$ in $\Qp$ is $x$, and $s\notin L$, so neither player has claimed $vs$ or $us$. In particular, $s$ is open for $\{x,v\}$, and claiming $vs$ reduces the potential to $2t-1$. All other probes use unused vertices and hence close no open vertex. The edges $uw_i$ played in acceptance miss both cores. Thus the desired bound holds immediately before $g_1$, whenever a probe is declined.

We must also check safety if $\Pone$ accepts the exceptional probe $vs$. By Claim~\ref{cl:case2}(d), in $\Qp\cup\{us\}$ the neighbors of $s$ are $x,u$, and the neighbors of $u$ are $s$ and possibly $x$. Thus neither $u$ nor $s$ lies on a cycle of length four, so both are $1$-safe. As before, accepting a probe at an unused vertex preserves $1$-safety and makes the new vertex $1$-safe by Lemma~\ref{lem:threat}(iii). Hence Claim~\ref{cl:even}(c) applies throughout the probing procedure.

\emph{After a probe is declined.} Still assuming $c_0\ge t-2$, let $vw$ be the declined probe. By Claim~\ref{cl:even}(c), after each of $g_1$ and $g_2$ the vertex $u$ is safe and any threat must have cores $x,v$. Since $p(x,v)\le 2t-1$ immediately before $g_1$, Lemma~\ref{lem:potential}(i) gives $p(x,v)\le 2t$ after $g_1$. Thus there is no threat by Lemma~\ref{lem:potential}(ii), and $\Ptwo$ can claim $uw$. This establishes (F1) without changing the potential.

After $g_2$ we have $p(x,v)\le 2t+1$. If $p(x,v)\le 2t$, there is still no threat and Lemma~\ref{lem:forcing} applies. Otherwise $\Ptwo$ blocks at $\{x,v\}$. He continues to block whenever $p(x,v)=2t+1$ at his turn and starts the forcing procedure as soon as $p(x,v)\le 2t$.

\emph{Safety during the blocks.} Consider any turn at which $\Ptwo$ blocks. To reach $2t+1$ after $g_2$ from at most $2t-1$ before $g_1$, both $g_1$ and $g_2$ must have increased the potential by one. Each subsequent move of $\Pone$ up to the turn under consideration must also have raised it from $2t$ to $2t+1$. By Lemma~\ref{lem:potential}(i), each such move was a core edge of $\{x,v\}$ whose complement $\Ptwo$ did not own at the time. In particular, none meets any probe vertex $w_i$. Indeed, $\Ptwo$ owns $vw_i$, so $\Pone$ can neither claim $vw_i$ nor increase the potential by claiming $xw_i$.

We show that every vertex outside $\{x,v\}$ is $2$-safe. This bound will ensure that these vertices are still safe one move after the last block, if there is one.

Each accepted probe at a previously unused vertex $w_i$ has left $w_i$ of degree one in $\Pone$'s graph. Temporarily delete these leaves. Each is itself $1$-safe, and none can be a common neighbor of two vertices, so this deletion preserves all common-neighbor counts among the remaining vertices.

Put $C=\{x,v\}$. Every edge of the star in $Q$ meets $x$, every link meets $v$, and each move $g_i$ so far is a core edge of $C$. Thus the only remaining edges that can have both ends outside $C$ are $e^*$, if present, and, if the exceptional probe was accepted, $us$. When both are present they are disjoint by Claim~\ref{cl:case2}(d). Thus each vertex outside $C$ has at most one neighbor outside $C$. Two vertices outside $C$ cannot have a common neighbor outside $C$, so they have at most two common neighbors in all. A vertex outside $C$ and one in $C$ have at most one common neighbor outside $C$ and at most one in $C$, namely the other member of $C$. This proves the $2$-safety assertion.

A block leaves $\Pone$'s graph unchanged. Hence only $x,v$ could be cores of a threat by Lemma~\ref{lem:threat}(i), and the block lowers $p(x,v)$ to $2t$, excluding this pair as well by Lemma~\ref{lem:potential}(ii). Thus $\Pone$ cannot win on the next move. If the blocks continue indefinitely, this proves the desired conclusion.

Suppose instead that the blocks end. After the response of $\Pone$ to the last block, $\Ptwo$ wins immediately if he can. Otherwise $p(x,v)\le 2t$, since the response could raise the potential by at most one and a rise to $2t+1$ would require another block. By Lemma~\ref{lem:threat}(ii), every vertex outside $C$ is now $3$-safe and hence safe since $t\ge 4$. In particular, $u$ is safe. As before, the potential bound excludes a threat with cores $x,v$, the only possible pair. Conditions (F1) and (F2) have held since $\Ptwo$ claimed $uw$, so Lemma~\ref{lem:forcing} applies with $a=u$ and $b=v$.

\begin{proof}[Proof of Theorem~\ref{thm:main}]
By Claim~\ref{cl:star}(c), $\Pone$ cannot win up to and including the second reply. Section~\ref{sec:caseA} covers the case in which a potential core pair survives that reply. Otherwise Section~\ref{sec:caseB} applies if $\Ptwo$ obtains $t$ links, and Section~\ref{sec:even} handles the only remaining possibility, the even split. Thus Strategy~\ref{str:main} prevents $\Pone$ from ever completing $H$. Since strategy stealing also rules out a winning strategy for $\Ptwo$, the game is a draw.
\end{proof}

\section{The finite board}\label{sec:finite}

The forcing procedure on $K_\infty$ uses a new vertex at every
step. On $K_n$ we can often use a vertex already touched by $\Pone$.
The point is to make the forced reply a bridge in $\Pone$'s graph.

\begin{proof}[Proof of Theorem~\ref{thm:finite}]
Fix $t\ge 4$ and $n\ge 6t$, and write $H=K_{2,t+1}(t-2)$.
Let $G$ be $\Pone$'s current graph on all $n$ vertices and
$\tau(G)$ its number of tree components, including isolated vertices.
Adding an edge within or between components cannot increase $\tau(G)$.

If $\Pone$ wins on his $m$-th move, the component $\Gamma$ of $G$ containing
the winning copy satisfies
\[
 e(\Gamma)-|V(\Gamma)|\ge e(H)-|V(H)|=3t-(2t+1)=t-1.
\]
Indeed, contracting the copy of $H$ leaves a connected graph,
so at least $|V(\Gamma)|-|V(H)|$ edges of $\Gamma$ lie outside the copy.
Each tree component contributes $-1$ to $e(G)-n$ and every other
component contributes a nonnegative amount. Thus at a win,
\begin{equation}\label{eq:trees}
             m=e(G)\ge n-\tau(G)+t-1.
\end{equation}
Once $\tau(G)\le t+2$, every subsequent win by $\Pone$ therefore
takes at least $n-3$ moves. It suffices to prevent $\Pone$ from
winning while $\tau(G)\ge t+3$.

We regard $K_n$ as a subgraph of $K_\infty$. Threats, checks against $\Ptwo$ and potential core pairs are understood in $K_\infty$, exactly as in Section~\ref{sec:proof}. Thus a copy of $H$ whose unclaimed edge leaves $K_n$ still counts as a threat, and a potential core pair may contain a vertex outside $K_n$. As $\Pone$ claims only edges of $K_n$, all statements of Section~\ref{sec:proof} about a position remain valid, and $\Pone$ cannot win at his next move whenever $\Ptwo$ is not in check. All moves of $\Ptwo$ must lie in $K_n$. In particular, unused vertices are always taken in $K_n$, and he takes an immediate win whenever one is available there. Put $U=\{u,v\}\cup L$, so that $|U|=2t$ and all links lie in $U$.

We follow Strategy~\ref{str:main} with the following changes, which are justified below.
\begin{enumerate}[label=\textup{(M\arabic*)}, nosep]
\item In Case~A, if $u$ belongs to the potential core pair which exists after the second reply, then $\Ptwo$ first claims an edge $uz_0$ for an unused vertex $z_0$, and only then applies (A1)--(A3).
\item In (A3), if a link is still unclaimed, then $\Ptwo$ claims a link instead of starting the forcing procedure. After his $(t+1)$-th link, in (A3) or in (B2), he wins at his next turn by claiming an edge from $u$ to a vertex outside $U$, unless he has won before.
\item Probes in Case~2 with $c_0\ge t-2$ are chosen exactly as in Section~\ref{sec:even}. For every other probe $bw$ and for every forcing move $bw$, the vertex $w$ is taken in a suitable tree component of $G$ and need not be unused.
\item As soon as $\tau(G)\le t+2$ at one of his turns, $\Ptwo$ may play arbitrarily from then on.
\end{enumerate}

\emph{The initial moves and the blocks.}
Stage~1 and the choice of $v$ require no change. Indeed, up to the choice
of $v$, the edges of $\Pone$ meet at most $4t-2$ vertices and
the star of $\Ptwo$ has $2t-1$ vertices. As $6t-3<n$, there
are enough unused vertices throughout, even for the first move
of $\Ptwo$.

The blocks of the strategy are made at $\{x,y\}$ in Case~A and at $\{x,v\}$ in Case~B. In Case~A, after the second reply the $2t+1$ edges of $\Pone$ join $x$ and $y$ to at most $2t-1$ other vertices, so $x$ and $y$ have at least two common neighbors in $G$. In (B1) the vertices $x$ and $v$ have $t$ common neighbors, and in the only branch of the even split requiring blocks they have $c_0\ge t-2\ge 2$ common neighbors already at the moment of the even split. Thus whenever $\Ptwo$ blocks at a pair, the two vertices of the pair lie on a $4$-cycle in $G$, and each open vertex is adjacent to one of them. Every block therefore lies in $K_n$, and neither of its ends can ever again belong to a tree component.

\emph{Rule} (M1).
Suppose that $u$ belongs to the pair surviving the second reply, and write that pair as $\{u,h\}$. The first two edges of $\Pone$ miss $u$ and hence both meet $h$. Write the second edge as $h\ell$. The vertex $\ell$ is distinct from the ends of $e_1$, so either $\ell=\ell_1$ or the rule in Stage~1 gives $\ell=\ell_2$. Since $\Ptwo$ owns $u\ell$, the edge $h\ell$ contributes nothing to $p(u,h)$. As each unit of $p(u,h)$ accounts for a distinct edge of $\Pone$, we get $p(u,h)\le 2t$ after the second reply.

At this moment the edges of $\Pone$ meet at most $2t+1$ vertices, namely $u$, $h$ and at most $2t-1$ others, and all edges of $\Ptwo$ lie in $U$. So an unused vertex $z_0$ exists, and $\Ptwo$ claims $uz_0$, which does not change $p(u,h)$. Now $p(u,h)\le 2t$, $\kappa=2$ and $F=\emptyset$, which is \eqref{eq:after}. Hence $\Pone$ cannot win on his next move, and his reply restores \eqref{eq:turn}. Play resumes with (A1)--(A3).

\emph{Rule} (M2).
Consider a turn at which $\Ptwo$ claims his $(t+1)$-th link, in (A3) or in (B2). Before this move he is not in check. After it, the $t+1$ vertices of $L$ which his links join to $v$ are common neighbors of $u$ and $v$ in $\Ptwo$'s graph, and $u$ is joined to the other $t-3$ vertices of $L$. Hence any edge of $\Ptwo$ from $u$ to a vertex outside $U$ completes $H$ for him. If he already owns such an edge, for instance the edge $uz_0$ of (M1) or a block joining $u$ to a vertex outside $U$, then the $(t+1)$-th link itself completes $H$.

Otherwise $\Pone$ cannot win with his reply, because $\Ptwo$ was not in check. In (A3) the vertex $u$ is then outside the pair $\{x,y\}$, so before this reply $d_G(u)\le 2+|F|\le t+1$, and $d_G(u)\le t+2$ after it. In (B2), $\Pone$ has only $3t$ edges after the reply. In both cases $d_G(u)\le 3t<n-2t$, so at least one of the $n-2t$ edges from $u$ to the vertices outside $U$ does not belong to $\Pone$. By assumption it does not belong to $\Ptwo$ either, so $\Ptwo$ claims it and wins.

Consequently, when the forcing procedure starts in (A3) or (B3), all links have been claimed. In (B1) this holds even before the first block, as shown in Section~\ref{sec:caseB}. Thus, outside the even split, $\Pone$ owns $t-2$ links when the forcing procedure starts, and these links join $t-1$ vertices of $U$ in $G$. Hence at most $2t-(t-2)=t+2$ components of $G$ meet $U$. If $\Ptwo$ owns $uz_0$, then $u$ belongs to the pair of Case~A and lies on a $4$-cycle of $G$, so at most $t+1$ tree components meet $U$, and at most $t+2$ meet $U\cup\{z_0\}$.

\emph{Rule} (M3).
In the even split the $t-1$ links of $\Pone$ leave at most $t+1$ components of $G$ meeting $U$. In Case~2 with $c_0\ge t-2$, $\Ptwo$ uses the probes of Section~\ref{sec:even}, including the exceptional first probe when it is prescribed. As $c_0>0$, the vertex $x$ lies in the component of $v$, and every accepted probe vertex is joined to $u$ in $G$. Thus, before each probe at an unused vertex, only $e^*$, if present, can account for used vertices outside the components meeting $U$. So at most $t+2$ components of $G$ contain used vertices. As $\tau(G)\ge t+3$, some tree component consists of a single unused vertex, and $\Ptwo$ takes it for the probe. The argument of Section~\ref{sec:even} which deletes leaves during the blocks therefore applies unchanged.

For every other probe $bw$, and for every forcing move $bw$, $\Ptwo$ chooses $w$ in a tree component of $G$ which is disjoint from $U$ and satisfies the following additional conditions.
\begin{itemize}[leftmargin=1.6em,nosep]
\item While probing in Case~2 with $c_0\le t-3$, it is not the component of $x$.
\item During forcing outside the even split, it is not the component of $z_0$ if $\Ptwo$ owns $uz_0$.
\item During forcing after the even split, it is not the component of the vertex of the declined probe.
\end{itemize}
By the counts above, at most $t+2$ tree components are excluded in each case. Hence such a component exists as long as $\tau(G)\ge t+3$.

No edge of $\Ptwo$ meets the chosen component. Indeed, his star and his links lie in $U$, and all blocks have their ends in components containing cycles. For each earlier probe or forcing move $bw_i$ which $\Pone$ answered by $aw_i$, the vertex $w_i$ lies in the component of $a\in U$. The only other edges of $\Ptwo$ are $uz_0$ and the two edges at the vertex of the declined probe, and the components of these vertices were excluded. Since $a,b\in U$, neither $aw$ nor $bw$ belongs to $G$, so both are unclaimed.

If $\Pone$ answers $bw$ with $aw$, the edge $aw$ joins different
components of $G$. Adding this bridge preserves $k$-safety for
every $k\ge 1$. Indeed, common-neighbor counts within each old
component are unchanged, and two vertices from different old
components now have at most one common neighbor. Moreover, $w$ was
$1$-safe before this move, since its component was a tree and thus
contained no cycle of length four. So $w$ is still $1$-safe.

Thus the modified probes preserve the hypothesis of
Claim~\ref{cl:even}(c), since $t-3\ge 1$. In Case~2 with
$c_0\le t-3$, the accepted edges still miss $x$ and $v$, so
$c(x,v)\le c_0+i\le t-1$ after $g_i$ for $i=1,2$. Hence in
both cases in which the probes are modified, there is no threat
after either $g_1$ or $g_2$. As before, $\Ptwo$ can complete
the declined probe after $g_1$ and start forcing after $g_2$.

For a forcing move, $w$ had no incident edge
of $\Ptwo$ before $bw$ was played. Thus $aw$ still completes
$H$ for $\Ptwo$ if $\Pone$ fails to claim it. If $\Pone$ does
claim it, both ends are safe, so no new threat arises by
Lemma~\ref{lem:threat}(i).

Altogether, as long as $\tau(G)\ge t+3$ at his turns, after each of his
moves $\Ptwo$ has either won or is not in check, so $\Pone$ cannot win.
This justifies (M1)--(M3).
Once $\tau(G)\le t+2$, $\Ptwo$ may play arbitrarily as in (M4), since
\eqref{eq:trees} and monotonicity give $m\ge n-3$ at any
win by $\Pone$.
\end{proof}

\section{Concluding remarks}\label{sec:remarks}

Our proof uses the assumption $t\ge 4$ in several places, for instance in Lemma~\ref{lem:potential}(iv), in rule (B3) and in both cases of the even split. We can also prove Theorem~\ref{thm:main} for $t=3$, that is, for the target $K_{2,4}(1)$. However, our proof of this case requires a much longer case analysis, in which $\Ptwo$ sometimes has to change the cores of his auxiliary graph, and we do not include it here. For $t=2$ the target is $K_{2,3}$, and $\Pone$ wins within a bounded number of moves, even on two boards~\cite{AGXY}.
Bowler and Ortm\"uller~\cite{BO2} showed that $\Pone$ also has a winning strategy on $K_\infty$ for the target obtained from $K_{2,3}$ by joining its two vertices of degree three.

\section*{Acknowledgments}

We sincerely thank Zixiang Xu and Jun Gao for their valuable suggestions during discussions and their meticulous proofreading, which have greatly improved the quality of this article.

\section*{Declaration of AI use}

In~\cite{AGXY}, the two authors together with Gao and Xu constructed the family
$K_{2,t+1}(t-2)$ and proved that, for each fixed $t\ge 3$, the
first player cannot force a win on $K_n\sqcup K_n$ in a number
of moves bounded independently of $n$. In the concluding remarks
of that paper, it was suggested that the same family might have this
property on a single board $K_n$.

With the assistance of OpenAI's ChatGPT (GPT-6.3), we developed the drawing strategy for the second player on $K_\infty$ and
obtained the proof of Theorem~\ref{thm:main} for $t\ge 4$. We have reviewed the manuscript and take full responsibility for its mathematical
correctness and content.

\begingroup
\small\linespread{0.97}\selectfont
\raggedright

\endgroup

\end{document}